\documentclass[11pt,a4paper,reqno]{amsart}
\usepackage[T1]{fontenc}
\usepackage[utf8]{inputenc}
\usepackage{lmodern,amsmath,amssymb,mathtools}
\usepackage[margin=28mm,headheight=14pt]{geometry}
\usepackage{microtype,needspace,xurl}
\usepackage{tikz-cd}
\usepackage[hidelinks,unicode]{hyperref}
\newtheorem{theorem}{Theorem}[section]
\newtheorem{lemma}[theorem]{Lemma}
\newtheorem{proposition}[theorem]{Proposition}
\theoremstyle{definition}
\newtheorem{definition}[theorem]{Definition}

\newcommand{\E}{\mathcal E}
\newcommand{\LL}{\mathcal L}
\DeclareMathOperator{\cf}{cf}
\newcommand{\doi}[1]{\mbox{\href{https://doi.org/#1}{doi:\nolinkurl{#1}}}}

\title[The large cardinal strength of co-well-poweredness in accessible categories]
{The large cardinal strength of co-well-poweredness in accessible categories}
\author{Gabriel Fernandes}
\address{Instituto de Ci\^encias Matem\'aticas e de Computa\c c\~ao,
Universidade de S\~ao Paulo, S\~ao Carlos, SP 13566-590, Brazil}
\email{fernandes@icmc.usp.br}
\thanks{Gabriel Fernandes was supported in part by grant~\#2025/09425-1,
S\~ao Paulo Research Foundation (FAPESP)}
\author{Matheus Duzi}
\address{Instituto de Ci\^encias Matem\'aticas e de Computa\c c\~ao,
Universidade de S\~ao Paulo, S\~ao Carlos, SP 13566-590, Brazil}
\email{matheus.duzi.costa@usp.br}
\date{}
\subjclass[2020]{Primary 18C35, 03E55. Secondary 03C55}
\keywords{Accessible category, epimorphism, almost strongly compact cardinal, uniform ultrafilter}
\hypersetup{
  pdftitle={The large cardinal strength of co-well-poweredness in accessible categories},
  pdfauthor={Gabriel Fernandes and Matheus Duzi},
  pdfkeywords={accessible categories, epimorphisms, almost strong compactness, uniform ultrafilters}}
\begin{document}
\begin{abstract}
We prove that every accessible category is co-well-powered if and only if
there is a proper class of almost strongly compact cardinals.
The implication from the large-cardinal hypothesis was established
in earlier work. For the converse, when the almost strongly compact
cardinals are bounded, we use stationary partitions to construct an
accessible category with an initial object admitting epimorphisms
to structures of arbitrarily large cardinality.
\end{abstract}
\maketitle
\section{Introduction}
The question of the set-theoretic strength of co-well-poweredness
for accessible categories was posed by Adámek and Rosický in 1994
\cite[Problem~11(b)]{ar} (see also~\cite[Section~XI.1]{hirata}).
It was already known from the work of Makkai and Paré
\cite[Proposition~6.2.2 and Theorem~6.3.8(i)]{mp} that the existence
of a proper class of strongly compact cardinals implies that every
accessible category is co-well-powered. Conversely,
\cite[Example~A.19]{ar} shows that this statement implies the existence
of a proper class of measurable cardinals. This lower bound is also
recorded in~\cite[Proposition~XI.4.1]{hirata}. Related constructions
under the assumption that there are no measurable cardinals are
discussed in~\cite{mo}.

The problem was revisited in
\cite[Corollary~7.6 and the discussion following it]{bcmr}, where its
precise consistency strength was still left open. More recently,
the sufficient large cardinal assumption was weakened to the
existence of a proper class of almost strongly compact cardinals
\cite[Corollary~XI.3.3]{hirata}.

In this paper, we prove the converse of the latter implication,
thereby obtaining a large cardinal characterization of
co-well-poweredness for accessible categories and answering
Problem~11(b).

We now recall the basic concepts needed to formulate the problem
and then state its solution as Theorem~\ref{thm:main}.

\begin{definition}
Two epimorphisms \(e\colon A\to B\) and \(e'\colon A\to B'\) represent
the same \emph{quotient} of \(A\) if \(e'=u\circ e\) for some isomorphism
\(u\colon B\to B'\).
A \emph{set of representatives of the quotients of \(A\)} is a set
\(\mathcal R\) of epimorphisms with domain \(A\), each with its specified
codomain, such that for every epimorphism \(e\colon A\to B\) there
exist an epimorphism \(r\colon A\to C\) in \(\mathcal R\) and an
isomorphism \(u\colon B\to C\) satisfying \(r=u\circ e\).
A category is \emph{co-well-powered} if for every object \(A\)
there exists such a set of representatives.
\end{definition}

\begin{definition}
Let \(\kappa\) be an infinite regular cardinal. A partially ordered set
\(I\) is \emph{\(\kappa\)-directed} if each subset of \(I\) of cardinality
less than \(\kappa\), including the empty set, has an upper bound in \(I\).
A \emph{\(\kappa\)-directed diagram} consists of a family of objects
\((X_i)_{i\in I}\) indexed by a \(\kappa\)-directed set \(I\) and morphisms
\(t_{ij}\colon X_i\to X_j\) for \(i\leq j\), such that
\[
 t_{ii}=\mathrm{id}_{X_i},\qquad
 t_{jk}\circ t_{ij}=t_{ik}\quad(i\leq j\leq k).
\]
\end{definition}

\begin{definition}
Let \((X_i,t_{ij})_{i\leq j\text{ in }I}\) be a \(\kappa\)-directed diagram
in a category \(\mathcal K\). A family of morphisms \(u_i\colon X_i\to X\)
in \(\mathcal K\) is called \emph{compatible} if
\(u_j\circ t_{ij}=u_i\) for every \(i\leq j\).
If \(\mathcal K\) is a subcategory of a category \(\mathcal C\), we say
that \(\mathcal K\) is \emph{closed under \(\kappa\)-directed colimits in
\(\mathcal C\)} if every \(\kappa\)-directed diagram in \(\mathcal K\)
whose colimit exists in \(\mathcal C\) has a colimit cocone in
\(\mathcal C\) consisting of an object \(X\) of \(\mathcal K\)
and morphisms \(u_i\colon X_i\to X\) of \(\mathcal K\).
\end{definition}

For a colimit cocone, the following diagram illustrates the universal
property for \(i\leq j\). The compatible family \((v_i)_{i\in I}\) determines
the unique morphism \(v\colon X\to Y\) indicated by the dashed arrow.
For closure in \(\mathcal C\), the objects \(X_i,X_j,X\) and the
morphisms \(t_{ij},u_i,u_j\) must belong to \(\mathcal K\);
the universal property is required for every compatible family
in \(\mathcal C\), not only in \(\mathcal K\).
\[
\begin{tikzcd}[column sep=large,row sep=large]
 X_i \arrow[rr,"t_{ij}"] \arrow[dr,"u_i"'] \arrow[ddr,bend right=20,"v_i"']
 && X_j \arrow[dl,"u_j"] \arrow[ddl,bend left=20,"v_j"] \\
 & X=\operatorname{colim}_{i\in I}X_i \arrow[d,dashed,"\exists!v"] & \\
 & Y &
\end{tikzcd}
\]
\begin{definition}
An object \(P\) is \emph{\(\kappa\)-presentable} if, for every
\(\kappa\)-directed colimit \((X,(u_i)_{i\in I})\) of a diagram
\((X_i,t_{ij})_{i\leq j\text{ in }I}\), the following conditions hold:
\begin{enumerate}
\item For every \(f\colon P\to X\), there are \(i\in I\) and
\(g\colon P\to X_i\) with \(u_i\circ g=f\).
\item If \(g\colon P\to X_i\) and \(h\colon P\to X_j\) satisfy
\(u_i\circ g=u_j\circ h\), there is \(k\geq i,j\) with
\(t_{ik}\circ g=t_{jk}\circ h\).
\end{enumerate}
\end{definition}
These two conditions are illustrated below, respectively. In the
second diagram equality of the two composites into \(X\) is the
hypothesis, and equality of the composites into \(X_k\) is the conclusion.
\[
\begin{tikzcd}[column sep=large,row sep=large]
 P \arrow[r,"f"] \arrow[dr,dashed,"g"'] & X \\
 & X_i \arrow[u,"u_i"']
\end{tikzcd}
\qquad
\begin{tikzcd}[column sep=large,row sep=large]
 & P \arrow[dl,"g"'] \arrow[dr,"h"] & \\
 X_i \arrow[dr,dashed,"t_{ik}"'] \arrow[ddr,bend right=20,"u_i"']
 && X_j \arrow[dl,dashed,"t_{jk}"] \arrow[ddl,bend left=20,"u_j"] \\
 & X_k \arrow[d,"u_k"] & \\
 & X &
\end{tikzcd}
\]
In the second diagram, $k\geq i,j$ is a stage whose existence is
required by the conclusion. The hypothesis is that the composites
into $X$ agree. At the chosen stage the composites into $X_k$ agree,
and $u_i=u_k\circ t_{ik}$ and $u_j=u_k\circ t_{jk}$.

\begin{definition}
A category is \emph{\(\kappa\)-accessible} if it has all
\(\kappa\)-directed colimits and there is a set of \(\kappa\)-presentable
objects such that each object is a \(\kappa\)-directed colimit of
objects from that set (up to isomorphism). A category is
\emph{accessible} if it is \(\kappa\)-accessible for some infinite
regular cardinal \(\kappa\).
\end{definition}

We thus obtain:

\begin{theorem}\label{thm:main}
	In ZFC, every accessible category is co-well-powered if and only if
	there is a proper class of almost strongly compact cardinals.
\end{theorem}

To express the categorical assertion in the first-order language of set
theory, we use presentations by infinitary theories. As recalled
in~\cite[Section~2]{br}, every accessible category is equivalent to
the category of models and homomorphisms of a set-sized basic
infinitary theory, and every such category is accessible. A signature,
a theory, a model, and a homomorphism can be coded by sets. For each
set-coded infinitary formula, satisfaction in a set-sized structure is
defined by recursion on its syntax. Thus the assertion that every
accessible category is co-well-powered can be expressed by quantifying
over codes for theories and their models: for every such theory \(T\)
and every model \(A\), there is a set of epimorphisms with domain \(A\)
such that every epimorphism with domain \(A\) is isomorphic over \(A\)
to one in that set. Being an epimorphism and being an isomorphism are
also first-order properties of the corresponding codes. Equivalences
preserve and reflect epimorphisms and induce bijections between the
quotient classes of corresponding objects. They therefore preserve and
reflect co-well-poweredness. This gives a first-order sentence in the language of set theory
without quantification over arbitrary proper classes.

\section{The set-theoretic hypothesis}

\begin{definition}
A filter is \emph{\(\delta\)-complete} if it is closed under
intersections of fewer than \(\delta\) members.
For uncountable cardinals \(\delta\leq\tau\), we say that \(\tau\) is
\emph{\(\delta\)-strongly compact} if, for every set \(X\) and every
proper \(\tau\)-complete filter \(F\) on \(X\), there is a
\(\delta\)-complete ultrafilter \(U\) on \(X\) with \(F\subseteq U\).
An uncountable cardinal \(\tau\) is
\emph{almost strongly compact} if it is \(\delta\)-strongly compact
for each uncountable \(\delta<\tau\). We allow singular \(\tau\).
An ultrafilter on a cardinal \(\lambda\) is \emph{uniform} if all its
members have cardinality \(\lambda\).
\end{definition}

We first derive a consequence of the nonexistence of a proper class
of almost strongly compact cardinals. We use two results from the literature.

\begin{theorem}[{\cite[Proposition~2.4]{btr}}]\label{thm:btr}
There is a proper class of almost strongly compact cardinals if and
only if for every uncountable cardinal \(\mu\) there is a
\(\mu\)-strongly compact cardinal.
\end{theorem}
The authors of~\cite{btr} use the notation \(L_{\mu,\omega}\)-compact
for \(\mu\)-strongly compact (see~\cite[Definition~2.3]{btr}).
The cited proposition also quantifies over \(\mu=\omega\), for which
the filter extension property follows from the ultrafilter lemma in ZFC.

\begin{theorem}[{\cite[Theorem~1.2]{usuba}}]\label{thm:usuba}
Let \(\delta\leq\tau\) be uncountable cardinals. Then \(\tau\) is
\(\delta\)-strongly compact if and only if for each regular cardinal
\(\lambda\geq\tau\) there exists a uniform \(\delta\)-complete
ultrafilter on \(\lambda\).
\end{theorem}

\begin{proposition}\label{prop:absence}
If the almost strongly compact cardinals are bounded, then there is
an uncountable regular cardinal \(\delta\) such that for every
cardinal \(\chi\) there is a regular cardinal
\(\lambda>\max\{\chi,\delta\}\) such that there is no uniform
\(\delta\)-complete ultrafilter on \(\lambda\).
\end{proposition}

\begin{proof}
Assume that the almost strongly compact cardinals are bounded.
By the contrapositive of Theorem~\ref{thm:btr}, there is an
uncountable cardinal \(\mu\) such that no cardinal
\(\tau\geq\mu\) is \(\mu\)-strongly compact.
Put \(\delta=\mu^+\). Then \(\delta\) is an uncountable regular
cardinal. We claim that no cardinal \(\tau\geq\delta\) is
\(\delta\)-strongly compact. Indeed, suppose otherwise.
For every set \(X\) and every proper \(\tau\)-complete filter
\(F\) on \(X\), there is a \(\delta\)-complete ultrafilter
\(U\) on \(X\) containing \(F\). Since
\(\mu<\delta\), each family of fewer than \(\mu\) members of \(U\)
also has fewer than \(\delta\) members, and hence its intersection
belongs to \(U\). Thus \(U\) is \(\mu\)-complete. This proves that
\(\tau\) is \(\mu\)-strongly compact, contradicting the choice of
\(\mu\).

Now fix a cardinal \(\chi\) and take
\(\tau=(\max\{\chi,\delta\})^+\).
Since \(\tau\geq\delta\) is not \(\delta\)-strongly compact,
Theorem~\ref{thm:usuba} gives a regular cardinal
\(\lambda\geq\tau\) such that there is no uniform
\(\delta\)-complete ultrafilter on \(\lambda\). In particular,
\[
 \lambda\geq\tau>\max\{\chi,\delta\}.
\]
Since \(\chi\) was arbitrary, such regular cardinals are unbounded.
\end{proof}

\section{Elementary embeddings}

\begin{definition}
Let \(\delta\) be an uncountable regular cardinal and let
\(\mathcal L\) be a signature. The logic \(L_{\delta,\delta}(\mathcal L)\)
allows conjunctions, disjunctions and blocks of quantifiers of length
less than \(\delta\). A function \(j\colon M\to N\) between the
underlying sets of two \(\mathcal L\)-structures is an
\emph{\(L_{\delta,\delta}\)-elementary embedding} if for every
\(L_{\delta,\delta}(\mathcal L)\)-formula \(\varphi\) and every tuple
\(\bar a\) of parameters from \(M\) of length less than \(\delta\),
\[
 M\models\varphi(\bar a)
 \quad\Longleftrightarrow\quad
 N\models\varphi(j(\bar a)).
\]
Here \(j(\bar a)\) is obtained by applying \(j\) to each coordinate.
For the formula \(x=y\), this equivalence implies that \(j\) is
injective.
\end{definition}

\begin{lemma}\label{lem:elem-access}
Let \(\delta\) be an uncountable regular cardinal and \(\Sigma\) a
set-sized finitary signature. For any set \(T\) of \(L_{\delta,\delta}(\Sigma)\)
sentences, the category of models of \(T\) and
\(L_{\delta,\delta}\)-elementary embeddings is accessible.
\end{lemma}

\begin{proof}
This is the accessibility of the category of models and elementary
embeddings stated in~\cite[Section~2]{br}, with
\(\kappa=\lambda=\delta\) in the notation there.
\end{proof}

In view of Proposition~\ref{prop:absence}, the following technical lemmas
will play an important role in the proof of the main theorem.

Recall that, for an uncountable regular cardinal \(\lambda\), a club
\(D\subseteq\lambda\) is a closed unbounded set: it is unbounded in
\(\lambda\) and contains every nonzero limit ordinal \(\beta<\lambda\)
with \(\sup(D\cap\beta)=\beta\).

\begin{lemma}\label{lem:cofinal}
Let \(\delta\) be an uncountable regular cardinal and let
\(\lambda\geq\delta\) be a regular cardinal. Assume that there is
no uniform \(\delta\)-complete ultrafilter on \(\lambda\).
Let \(\theta>\lambda\) be a limit
ordinal, let \(N\) be a transitive set, and let
\(j\colon(V_\theta,\in)\to(N,\in)\) be an
\(L_{\delta,\delta}\)-elementary embedding. Then
\[
 \sup j[\lambda]=j(\lambda).
\]
\end{lemma}

\begin{proof}
For each \(\alpha\leq\lambda\), elementarity implies that
\(N\) satisfies that \(j(\alpha)\) is an ordinal. In ZFC, an ordinal
is a transitive set whose elements are transitive.
Both conditions only quantify over elements of the set and their
elements, which belong to \(N\). Hence \(j(\alpha)\) is an ordinal in \(V\). Moreover, for \(\alpha<\gamma\leq\lambda\),
elementarity gives \(j(\alpha)\in j(\gamma)\), hence
\(j(\alpha)<j(\gamma)\).
Put \(s=\sup\{j(\alpha):\alpha<\lambda\}\leq j(\lambda)\).
Suppose that \(s<j(\lambda)\). Since \(s\in j(\lambda)\in N\) and
\(N\) is transitive, \(s\in N\).
Every \(X\subseteq\lambda\) has rank at most \(\lambda<\theta\),
so \(X\in V_\theta\).
Define
\[
 U=\{X\subseteq\lambda:s\in j(X)\}.
\]
We will show that \(U\) is a uniform \(\delta\)-complete ultrafilter,
contrary to the hypothesis. We first verify that it is a
\(\delta\)-complete ultrafilter.
Let \(0<\eta<\delta\), let \(X_i\subseteq\lambda\) for \(i<\eta\),
and put \(Y=\bigcap_{i<\eta}X_i\).
The structure \(V_\theta\) satisfies
\[
 \forall z\,\Big(z\in Y\leftrightarrow
       \bigwedge_{i<\eta} z\in X_i\Big).
\]
The sequence of parameters \((X_i)_{i<\eta}\) is assigned externally;
it is not required to belong to \(V_\theta\).
By \(L_{\delta,\delta}\)-elementarity, for every \(z\in N\),
\[
 z\in j(Y)\quad\Longleftrightarrow\quad
       \forall i<\eta\ (z\in j(X_i)).
\]
Since \(N\) is transitive and \(j(Y),j(X_i)\in N\), every element
of \(j(Y)\) or of any \(j(X_i)\) belongs to \(N\).
In particular every element of \(\bigcap_{i<\eta}j(X_i)\)
belongs to \(N\) (here \(\eta>0\)). For \(z\notin N\), neither
\(z\in j(Y)\) nor \(z\in\bigcap_{i<\eta}j(X_i)\) holds.
Consequently the equality
\[
 j(Y)=\bigcap_{i<\eta}j(X_i)
\]
holds in \(V\), with the intersection taken in \(V\).

Similarly, for \(X\subseteq\lambda\), the formula
\[
 \forall z\,(z\in\lambda\setminus X
 \leftrightarrow (z\in\lambda\land z\notin X))
\]
holds in \(V_\theta\), so elementarity gives, for each \(z\in N\),
\[
 z\in j(\lambda\setminus X)
 \quad\Longleftrightarrow\quad
 z\in j(\lambda)\ \land\ z\notin j(X).
\]
Every element of \(j(\lambda\setminus X)\)
and every element of \(j(\lambda)\) belongs to \(N\).
For \(z\in N\), membership in \(j(X)\) is ordinary membership.
Thus this equivalence holds for all \(z\in V\)
(the two sides are both false for \(z\notin N\)). In particular,
in \(V\) we have
\[
 j(\lambda\setminus X)=j(\lambda)\setminus j(X).
\]

Since \(s\in j(\lambda)\), we have \(\lambda\in U\).
Elementarity gives that \(j(\varnothing)\) has no elements in \(N\);
as \(N\) is transitive, it has no elements in \(V\). Hence
\(j(\varnothing)=\varnothing\) and \(\varnothing\notin U\).
If \(X\subseteq Z\subseteq\lambda\), elementarity implies that
for every \(z\in N\), \(z\in j(X)\) implies \(z\in j(Z)\).
All elements of \(j(X)\) belong to \(N\), so
\(j(X)\subseteq j(Z)\) in \(V\). In particular, if \(s\in j(X)\),
then \(s\in j(Z)\), proving that \(X\in U\) implies \(Z\in U\).
If \(X_i\in U\) for \(i<\eta<\delta\), the intersection identity
gives
\[
 s\in\bigcap_{i<\eta}j(X_i)=j\Bigl(\bigcap_{i<\eta}X_i\Bigr)
\]
when \(\eta>0\), so \(\bigcap_{i<\eta}X_i\in U\).
For \(\eta=0\), the intersection is \(\lambda\in U\).
For each \(X\subseteq\lambda\), since \(s\in j(\lambda)\), the
complement identity gives
\[
 X\notin U\iff s\notin j(X)\iff
 s\in j(\lambda\setminus X)\iff\lambda\setminus X\in U.
\]
Hence \(U\) is a \(\delta\)-complete ultrafilter on \(\lambda\).

For every \(\alpha<\lambda\),
\[
 j(\alpha)\leq s<j(\lambda)
 \quad\Longrightarrow\quad
 s\in j(\lambda)\setminus j(\alpha)=j(\lambda\setminus\alpha).
\]
Thus \(\lambda\setminus\alpha\in U\). If
\(X\subseteq\lambda\) has size less than \(\lambda\), regularity
gives \(\alpha<\lambda\) with \(X\subseteq\alpha\).
If \(X\in U\), then
\(X\cap(\lambda\setminus\alpha)=\varnothing\) would belong to
\(U\), a contradiction. Hence \(X\notin U\).
It follows that \(U\) is uniform, a contradiction.
\end{proof}

\begin{lemma}\label{lem:agreement}
Let \(\delta\) be an uncountable regular cardinal and let
\(\lambda\geq\delta\) be a regular cardinal. Assume that there is
no uniform \(\delta\)-complete ultrafilter on \(\lambda\).
Let \(\theta>\lambda\) be a limit
ordinal and let \(N\) be a transitive set. Suppose that
\(j,k\colon(V_\theta,\in)\to(N,\in)\) are
\(L_{\delta,\delta}\)-elementary embeddings and
\(j(\lambda)=k(\lambda)\). There is a club \(D\subseteq\lambda\)
such that \(\sup j[\beta]=\sup k[\beta]\) for every
\(\beta\in D\), and \(j(\beta)=k(\beta)\) whenever
\(\beta\in D\) and \(\cf(\beta)=\omega\).
\end{lemma}

\begin{proof}
By Lemma~\ref{lem:cofinal},
\[
 \sup j[\lambda]=j(\lambda)=k(\lambda)=\sup k[\lambda].
\]
Both embeddings are strictly increasing on ordinals. For each
\(\alpha<\lambda\), choose the least ordinal \(h(\alpha)<\lambda\)
such that
\[
 j(\alpha)<k(h(\alpha)),\qquad k(\alpha)<j(h(\alpha)).
\]
Such an ordinal exists: by cofinality choose \(\gamma,\gamma'<\lambda\)
with \(j(\alpha)<k(\gamma)\) and \(k(\alpha)<j(\gamma')\);
then \(\max\{\gamma,\gamma'\}\) satisfies both inequalities.
Set
\[
 D=\{\beta<\lambda:\beta\text{ is a nonzero limit ordinal and }
 h[\beta]\subseteq\beta\}.
\]
If \(\beta<\lambda\) is a limit point of \(D\), then for each
\(\alpha<\beta\) there is \(\gamma\in D\cap\beta\) above \(\alpha\).
Hence \(h(\alpha)<\gamma<\beta\), so \(\beta\in D\).
This proves that \(D\) is closed. To see that it is unbounded,
fix \(\xi<\lambda\) and define
\[
 \beta_0=\xi+1,\qquad
 \beta_{i+1}=\sup\bigl(\{\beta_i+1\}\cup
                  \{h(\alpha)+1:\alpha<\beta_i\}\bigr).
\]
Inductively, if \(\beta_i<\lambda\), the set in the definition of
\(\beta_{i+1}\) consists of ordinals below \(\lambda\) and has
cardinality less than \(\lambda\). Regularity gives
\(\beta_{i+1}<\lambda\). Since \(\lambda\) is uncountable and regular,
\(\beta=\sup_{i<\omega}\beta_i<\lambda\).
The sequence is strictly increasing. If \(\alpha<\beta\), choose
\(i<\omega\) with \(\alpha<\beta_i\); then
\(h(\alpha)<\beta_{i+1}<\beta\). Hence \(\beta\in D\) and
\(\beta>\xi\).

For \(\beta\in D\), the defining inequalities for \(h\) give
\[
 \sup j[\beta]\leq\sup k[h[\beta]]\leq\sup k[\beta]
 \leq\sup j[h[\beta]]\leq\sup j[\beta].
\]
In particular, \(\sup j[\beta]=\sup k[\beta]\).
If \(\cf(\beta)=\omega\), take an increasing sequence
\((\beta_i)_{i<\omega}\) cofinal in \(\beta\).
Since \(\delta>\omega\), the following is an
\(L_{\delta,\delta}\)-formula:
\[
 \forall z\,\Big(z\in\beta\leftrightarrow
                 \bigvee_{i<\omega}z\in\beta_i\Big).
\]
Elementarity gives the corresponding formula for \(j(\beta)\)
and \((j(\beta_i))_{i<\omega}\) in \(N\).
As these are ordinals in the transitive set \(N\), their elements
all belong to \(N\); hence
\(j(\beta)=\bigcup_{i<\omega}j(\beta_i)\) in \(V\).
The same holds for \(k\).
For every \(\alpha<\beta\) there is \(i<\omega\) with
\(\alpha<\beta_i\), so \(j(\alpha)<j(\beta_i)\) and
\(k(\alpha)<k(\beta_i)\). Therefore
\[
 j(\beta)=\sup_{i<\omega}j(\beta_i)=\sup j[\beta]
 =\sup k[\beta]=\sup_{i<\omega}k(\beta_i)=k(\beta).
\]
\end{proof}

\section{Proof of Theorem~\ref{thm:main}}
Suppose that \(0\) is an initial object. For each object \(B\),
let \(e_B\colon 0\to B\) be the unique morphism. Then the following characterization, which is easy to check, will play a key role in what follows
\begin{equation}\label{epic}
	e_B\text{ is epic}\quad\Longleftrightarrow\quad
	\text{for every }N\text{ there is at most one morphism }B\to N.
\end{equation}

\begin{proof}[Proof of Theorem~\ref{thm:main}]
Suppose first that there is a proper class of almost strongly compact
cardinals. The required categorical property follows from
\cite[Corollary~XI.3.3]{hirata}.

For the converse, suppose that the almost strongly compact cardinals
are bounded. Fix an uncountable regular cardinal \(\delta\) as in
Proposition~\ref{prop:absence}.

\noindent\emph{The category.}
We construct an accessible category in which the initial object
has no set of representatives of its epimorphic quotients.
Let \(\LL\) be the countable signature with a binary relation \(E\)
and constants \(c_n,d_n\) for \(n<\omega\). Let \(\mathcal K\)
be the category whose objects are nonempty \(\LL\)-structures with
\(E\) well-founded and extensional, and whose morphisms are
\(L_{\delta,\delta}(\LL)\)-elementary embeddings.
For such a structure \(M\), write \(|M|\) for the cardinality of
its underlying set.
In ZFC, a relation on a set is well-founded if and only if there is
no infinite descending sequence for that relation. Extensionality means
that distinct elements have distinct sets of \(E\)-predecessors.
Thus the objects of \(\mathcal K\) are exactly the models of the
following two \(L_{\delta,\delta}(\LL)\)-sentences:
\[
\begin{gathered}
 \forall x\,\forall y\,
 \bigl((\forall z\,(z\,E\,x\leftrightarrow z\,E\,y))\to x=y\bigr),\\
 \neg\exists(x_i)_{i<\omega}\ \bigwedge_{i<\omega}x_{i+1}\,E\,x_i.
\end{gathered}
\]
The second sentence belongs to \(L_{\delta,\delta}(\LL)\) because
\(\delta>\omega\). By Lemma~\ref{lem:elem-access}, the category
\(\mathcal K\) is accessible. Its accessibility cardinal need not be
\(\delta\).

Adjoining a new initial object \(0\) to \(\mathcal K\), with no
morphisms from objects of \(\mathcal K\) to \(0\), yields an accessible
category (compare \cite[Proposition~XI.4.1]{hirata}). Indeed, a
directed diagram containing an object of \(\mathcal K\) has a cofinal
tail in \(\mathcal K\), while a diagram consisting only of \(0\) has
colimit \(0\). Thus \(0\) and the presentable generators of
\(\mathcal K\) remain presentable and generate the extended category.
Denote it by \(\E_\delta\).

We will prove that there is no set of representatives of the
epimorphic quotients of \(0\). Suppose that \(\mathcal R\) is such a set.
Put
\[
 \chi=\sup\{\,|C|:e_C\in\mathcal R,\ C\ne 0\,\}.
\]
If \(B\ne 0\) and \(e_B\colon 0\to B\) is an epimorphism, then
there is an \(e_C\in\mathcal R\) representing the same quotient
as \(e_B\). By the definition of quotient, there is an isomorphism
\(u\colon B\to C\) with \(e_C=u\circ e_B\).
Since there is no morphism from \(B\) to \(0\), we have \(C\ne 0\).
The isomorphism \(u\) is a bijection between the underlying sets
of \(B\) and \(C\). Thus
\[
 |B|=|C|\leq\chi.
\]
To obtain a contradiction, we construct an object \(B\) of
\(\mathcal K\) with \(|B|>\chi\) for which \(e_B\) is epic.
By~\eqref{epic}, this requires that for each object \(N\) of
\(\E_\delta\) there be at most one morphism \(B\to N\).
There is no morphism \(B\to 0\), so we need only show that for
each object \(N\) of \(\mathcal K\) and every pair of
\(L_{\delta,\delta}\)-elementary embeddings \(j,k\colon B\to N\),
we have \(j=k\).

\smallskip
\noindent\emph{Construction of \(B\).}
By Proposition~\ref{prop:absence}, choose the least regular cardinal
\(\lambda_0>\max\{\chi,\delta\}\) such that there is no uniform
\(\delta\)-complete ultrafilter on \(\lambda_0\).
Having chosen \(\lambda_n\), use the same proposition to choose
the least regular cardinal \(\lambda_{n+1}>|V_{\lambda_n}|\)
such that there is no uniform \(\delta\)-complete ultrafilter on
\(\lambda_{n+1}\). Since \(\lambda_n\subseteq V_{\lambda_n}\),
\[
 \lambda_{n+1}>|V_{\lambda_n}|\geq\lambda_n.
\]
Recall that a subset of an uncountable regular cardinal \(\lambda\) is
stationary if it meets every club in \(\lambda\). The set
\(S^\lambda_\omega=\{\beta<\lambda:\cf(\beta)=\omega\}\) is a standard
example of a stationary subset of \(\lambda\).

Put \(\theta=\sup_{n<\omega}\lambda_n\). Then \(\theta\) is a limit
ordinal and \(\theta>\lambda_n\) for each \(n<\omega\). We will construct functions \(p_n\) on subsets of \(\lambda_{n+1}\)
so that the fiber over each $x\in V_{\lambda_n}$ is stationary in
$\lambda_{n+1}$. Agreement of two embeddings at points of cofinality
$\omega$ in a club will then imply their agreement on every element of
$V_{\lambda_n}$, provided they agree on $p_n$.
Their graphs will be elements of \(V_\theta\) and will interpret
the constants \(d_n\).

The stationary partition theorem states that every stationary subset of a regular
uncountable cardinal \(\lambda\) is the disjoint union of \(\lambda\)
stationary sets. We use the proof in
\cite[Theorem~6.15]{blumensath}. The historical attribution is recorded
there, with reference to~\cite{solovay}. For each
\(n<\omega\), apply this theorem to fix a partition
\((T_\xi)_{\xi<\lambda_{n+1}}\) of
\(S^{\lambda_{n+1}}_\omega\) into stationary sets.
Since \(|V_{\lambda_n}|<\lambda_{n+1}\), fix a surjection
\[
 q\colon\lambda_{n+1}\longrightarrow V_{\lambda_n}.
\]
Define the graph of a function by
\[
 p_n=\{(\beta,q(\xi)):\xi<\lambda_{n+1},\ \beta\in T_\xi\}.
\]
Since the \(T_\xi\) form a partition,
\(p_n\colon S^{\lambda_{n+1}}_\omega\to V_{\lambda_n}\)
is a function with \(p_n(\beta)=q(\xi)\) for \(\beta\in T_\xi\).
For every \(x\in V_{\lambda_n}\), choose \(\xi<\lambda_{n+1}\)
with \(q(\xi)=x\). Then
\[
 T_\xi\subseteq p_n^{-1}[\{x\}].
\]
Thus \(p_n\) is surjective and \(p_n^{-1}[\{x\}]\) is stationary in
\(\lambda_{n+1}\) for every \(x\in V_{\lambda_n}\).
If \((\beta,x)\in p_n\), then \(\beta<\lambda_{n+1}\)
and \(x\in V_{\lambda_n}\), so both coordinates have rank less
than \(\lambda_{n+1}\). Since \(\lambda_{n+1}\) is a limit ordinal,
the ordered pair \((\beta,x)=\{\{\beta\},\{\beta,x\}\}\) also
has rank less than \(\lambda_{n+1}\). Hence
\[
 p_n\subseteq V_{\lambda_{n+1}},\qquad
 p_n\in V_{\lambda_{n+1}+1}\subseteq V_{\lambda_{n+2}}
 \subseteq V_\theta.
\]
Also \(\lambda_{n+1}\in V_\theta\), so we can define the structure
\[
 B=\bigl(V_\theta,\in,(c_n^B,d_n^B)_{n<\omega}\bigr),\qquad
 c_n^B=\lambda_{n+1},\quad d_n^B=p_n.
\]

The membership relation on \(V_\theta\) is well-founded by
Foundation. It is extensional because \(V_\theta\) is transitive:
each element of a set in \(V_\theta\) belongs to \(V_\theta\).
Thus \(B\) is an object of \(\mathcal K\).

\smallskip
\noindent\emph{The epimorphism.}
Let \(N\) be an object of \(\mathcal K\) and let
\(j,k\colon B\to N\) be morphisms. We prove \(j=k\).
Since the relation \(E^N\) is well-founded and extensional, the
well-founded extensional collapse theorem gives a transitive set \(N^*\) and a
bijection \(\pi\colon N\to N^*\) such that
\[
 a\,E^N\,b\quad\Longleftrightarrow\quad\pi(a)\in\pi(b).
\]
Interpret the constants on \(N^*\) as \(\pi(c_n^N)\) and
\(\pi(d_n^N)\). Then \(\pi\) is an isomorphism of the structures;
in particular, \(\pi\circ j\) and \(\pi\circ k\) are
\(L_{\delta,\delta}\)-elementary embeddings. If \(\pi\circ j=\pi\circ k\),
injectivity of \(\pi\) gives \(j=k\). We may therefore replace
\(N,j,k\) by \(N^*,\pi\circ j,\pi\circ k\) and assume that \(N\)
is a transitive set with \(E^N=\in\).
Since \(j\) and \(k\) preserve the interpretations of the constants,
for every \(n<\omega\) we have
\[
 j(\lambda_{n+1})=k(\lambda_{n+1}),\qquad j(p_n)=k(p_n).
\]
Fix \(n<\omega\). By Lemma~\ref{lem:agreement} there is a club
\(D\subseteq\lambda_{n+1}\) such that \(j(\beta)=k(\beta)\) for every
\(\beta\in D\cap S^{\lambda_{n+1}}_\omega\). Given \(x\in V_{\lambda_n}\),
the set \(p_n^{-1}[\{x\}]\) is stationary in \(\lambda_{n+1}\).
Choose \(\beta\in D\cap p_n^{-1}[\{x\}]\). Thus \(p_n(\beta)=x\).
In \(V_\theta\), the statement \(p_n(\beta)=x\) means that
\(\{\{\beta\},\{\beta,x\}\}\in p_n\). This is a first-order
statement with parameters \(p_n,\beta,x\), using the usual
definition of an ordered pair. By elementarity,
\[
 N\models (j(\beta),j(x))\in j(p_n),\qquad
 N\models (k(\beta),k(x))\in k(p_n).
\]
Here \((a,b)\in p_n\) abbreviates the existence of an ordered pair
in \(p_n\). The witnesses to this assertion in \(N\) belong to \(N\).
The singleton and doubleton conditions defining the pair quantify
only over their elements. By transitivity, these conditions and the
membership assertion hold in \(V\) for the same witnesses.
Furthermore, \(V_\theta\) satisfies
\[
 \forall a\,\forall b\,\forall c\,
 \bigl(((a,b)\in p_n\land(a,c)\in p_n)\to b=c\bigr).
\]
By elementarity the corresponding assertion holds in \(N\)
for \(j(p_n)\). Since \(j(\beta)=k(\beta)\) and
\(j(p_n)=k(p_n)\), the two ordered pairs have the same first
coordinate and belong to \(j(p_n)\). Applying the assertion in
\(N\) gives \(j(x)=k(x)\).
For each \(x\in V_\theta=\bigcup_{n<\omega}V_{\lambda_n}\),
there is an \(n<\omega\) with \(x\in V_{\lambda_n}\).
Thus \(j=k\).
By~\eqref{epic}, \(e_B\colon 0\to B\) is epic and
\[
 |B|=|V_\theta|\geq\lambda_0>\chi.
\]
This contradicts the bound \(|B|\leq\chi\) established above.
Hence there is no set of representatives of the epimorphic quotients
of \(0\). Thus \(\E_\delta\) is accessible and is not co-well-powered.
\end{proof}

\section*{Acknowledgments}
The first author thanks Hugo Luiz Mariano and Gabriel Cerqueira
for helpful discussions on the co-well-poweredness problem
for accessible categories.

\section*{Use of generative AI}
OpenAI Codex assisted with the literature search, the development and
checking of the arguments, and the writing and typesetting of this note.

\end{document}